\pdfoutput=1
\documentclass[11pt,a4paper]{article}
\usepackage[T1]{fontenc}
\usepackage[utf8]{inputenc}
\usepackage{lmodern}
\usepackage{microtype}
\usepackage[margin=2.5cm]{geometry}
\usepackage{amsmath,amssymb,amsthm,bm,mathtools}
\usepackage{graphicx}
\usepackage{booktabs}
\usepackage{siunitx}
\usepackage{enumitem}
\usepackage{xcolor}
\usepackage{caption}
\usepackage{tikz}
\usetikzlibrary{arrows.meta,positioning,decorations.pathmorphing}
\usepackage[section]{placeins}
\usepackage[hidelinks]{hyperref}
\usepackage[capitalise]{cleveref}

\setlist{itemsep=2pt,topsep=4pt}
\newcommand{\T}{^{\mathsf T}}
\newcommand{\dtt}{\delta_{tt}}
\newcommand{\dtd}{\delta_{t\cdot}}
\newcommand{\dtp}{\delta_{t+}}
\newcommand{\dtm}{\delta_{t-}}
\newcommand{\mtp}{\mu_{t+}}
\newcommand{\mtd}{\mu_{t\cdot}}
\newcommand{\pt}{\partial}

\title{A modal model of the 1547 Alessandro Trasuntino harpsichord:\\
measurement, numerical design and validation}
\author{Michele Ducceschi\\[2pt]\small Department of Industrial Engineering, University of Bologna, Italy}
\date{December 2026}

\begin{document}
\maketitle

\begin{abstract}
\noindent
A physical model of the harpsichord built in 1547 in the workshop of Alessandro Trasuntino is presented. The model forms the sound engine of a digital copy of the instrument, and is validated against recordings of a modern acoustic copy. Each course is represented as a pair of unison strings, one plucked and one sympathetic, each modelled over its full length from nut to hitch pin and expanded on its sine modes. The bridge is introduced not as a termination but as a holonomic constraint at an interior point of both strings, enforced by a Lagrange multiplier, and moves according to a passive modal bank fitted to driving-point mobilities measured at the 45 string crossings. Partials exhibiting beating or two-stage decay are assigned one additional bridge mode each. The bridge force drives a modal bank fitted to measured bridge-to-microphone transfer functions. Time integration is carried out using a two-step scheme with exact modal frequencies and decay rates; the constraint, the damping of the dead segment and a scalar auxiliary variable (SAV) treatment of the geometric nonlinearity contribute low-rank corrections to an otherwise diagonal update, so that no matrix factorisation is required during time stepping. A discrete energy balance ensures numerical stability. Above approximately \SI{100}{Hz}, chord sequences rendered with the model and with recordings of the acoustic copy are in close agreement in their time--frequency structure.
\end{abstract}

\section{Introduction}
\label{sec:intro}

The NEMUS project (Numerical Restoration of Historical Musical Instruments)\footnote{\url{https://nemusproject.eu}} is concerned with the preservation of historical instruments through copies, both acoustic and numerical, as an alternative to restoration. For the harpsichord attributed to the workshop of Alessandro Trasuntino (Venice, 1547), now in the Tagliavini Collection in Bologna, an acoustic copy was built by Roberto Livi, and a digital copy was developed, played from an unmodified traditional keyboard fitted with optical sensors~\cite{nemus2026trasuntino}. This paper describes the physical model underlying the digital copy.

Physical modelling of plucked string instruments is by now a mature field. Approaches range from digital waveguides~\cite{smith1992waveguide,karjalainen1998plucked} with commuted body responses~\cite{valimaki2004harpsichord,valimaki2006rpp} to full time-domain simulations of strings, soundboard and surrounding air~\cite{chabassier2013piano}, with finite-difference and modal methods occupying the middle ground~\cite{bilbao2009nss,bensa2003piano,vanwalstijn2016tanpura}. The acoustics of the harpsichord has received comparatively less attention~\cite{fletcher1977harpsichord,fletcher1998physics,chaigne2016acoustics}. Waveguide models are efficient, but stiffness, nonlinearity and coupling between strings are not easily accommodated; full simulations require a structural model of the soundboard, and a computational budget well beyond real time. The model described here occupies an intermediate position, and was designed according to the following requirements:
\begin{enumerate}[label=(\roman*)]
\item each string is modelled over its full length, from nut to hitch pin, without an artificial termination at the bridge, and both strings of a course are coupled through the same bridge point;
\item the bridge response and the radiation are obtained from measurements on the instrument, rather than from a structural model of the soundboard;
\item the numerical scheme is provably stable, including in the presence of the geometric nonlinearity of the string;
\item the cost per sample is compatible with real-time operation from a keyboard.
\end{enumerate}
Requirement (i) is central. A modal expansion over the whole string, with the bridge entering as a constraint at an interior point, accounts for the dead segment, for the exchange of energy between string and soundboard, for the sympathetic string and for the extra modes responsible for beating, all within a single constrained system. As will be shown, each of these elements contributes a correction of low rank to an otherwise diagonal update, and the resulting scheme admits a discrete energy balance.

The measurements are described in \cref{sec:meas}. The model is presented in continuous form in \cref{sec:model} and in modal form in \cref{sec:modal}. The time-stepping scheme and its energy analysis are given in \cref{sec:scheme}. \Cref{sec:excitation,sec:calibration,sec:output} cover excitation, calibration against recordings and the output stage, and results are presented in \cref{sec:results}.

\section{Instrument and measurements}
\label{sec:meas}

\subsection{Bridge mobility and radiation}

Two sets of measurements on the finished acoustic copy enter the model directly. Both were taken with the 45 strings mounted and damped, by striking the bridge with an instrumented impact hammer at the crossing point of each string.

The first is the driving-point mobility $Y_b(\omega)$. Two accelerometers were used: one fixed near the treble end of the bridge (string~1), as a reference, and one moved to the struck point. Each point received 4--6 strikes, with peak forces of 34--\SI{72}{N}, recorded at \SI{51.2}{kHz} over windows of \SI{2}{s} (resolution \SI{0.5}{Hz}) and averaged with the H1 estimator~\cite{ewins2000modal}. Only motion normal to the soundboard was measured, which is also the only polarisation the model retains.

Locating the crossings requires a small amount of reconstruction. The maker's drawing shows the nut and bridge pins, but not the strings; each string was therefore placed where the distance from nut to bridge, measured along the string direction, equals its measured vibrating length. The crossings so obtained are nearly equally spaced (mean pitch \SI{1.36}{cm}, maximum deviation \SI{0.3}{cm} from a smooth curve). String~1 (\SI{14.5}{cm}) is C5 at \SI{994.66}{Hz} and string~45 (\SI{167.5}{cm}) is C1 at \SI{62.17}{Hz}. The short octave in the bass means that strings 41--45 sound E1, G1, D1, F1 and C1: pitch does not fall monotonically along the bridge, a detail that a player takes for granted and a model must not forget.

Averaged over the harmonics of each string, the conductance (the real part of the mobility) is nearly uniform along the bridge. At the fundamental, by contrast, it varies by more than \SI{30}{dB}: lowest in the bass, highest around B1--C2 and at C5. The first mode of the mounted board lies at \SI{62.5}{Hz}. Three artefacts should be mentioned. Above 1--\SI{2}{kHz}, on strings G2 to D1, the hammer point and the accelerometer do not coincide closely enough, and the measured conductance changes sign; the data are not reliable there. A weak resonance near \SI{33}{Hz}, common to all strings, is probably due to the case or its support. Finally, the mass of the moving accelerometer lowers the response slightly in the treble.

The second set of measurements is the radiation. The same strikes were recorded by two microphones in front of the instrument, giving for each string the transfer functions $H_{L,R}(\omega)$ from force at the bridge to pressure.

\subsection{Recordings of the acoustic copy}

\begin{figure}[!htbp]
\centering
\includegraphics[width=0.6\textwidth]{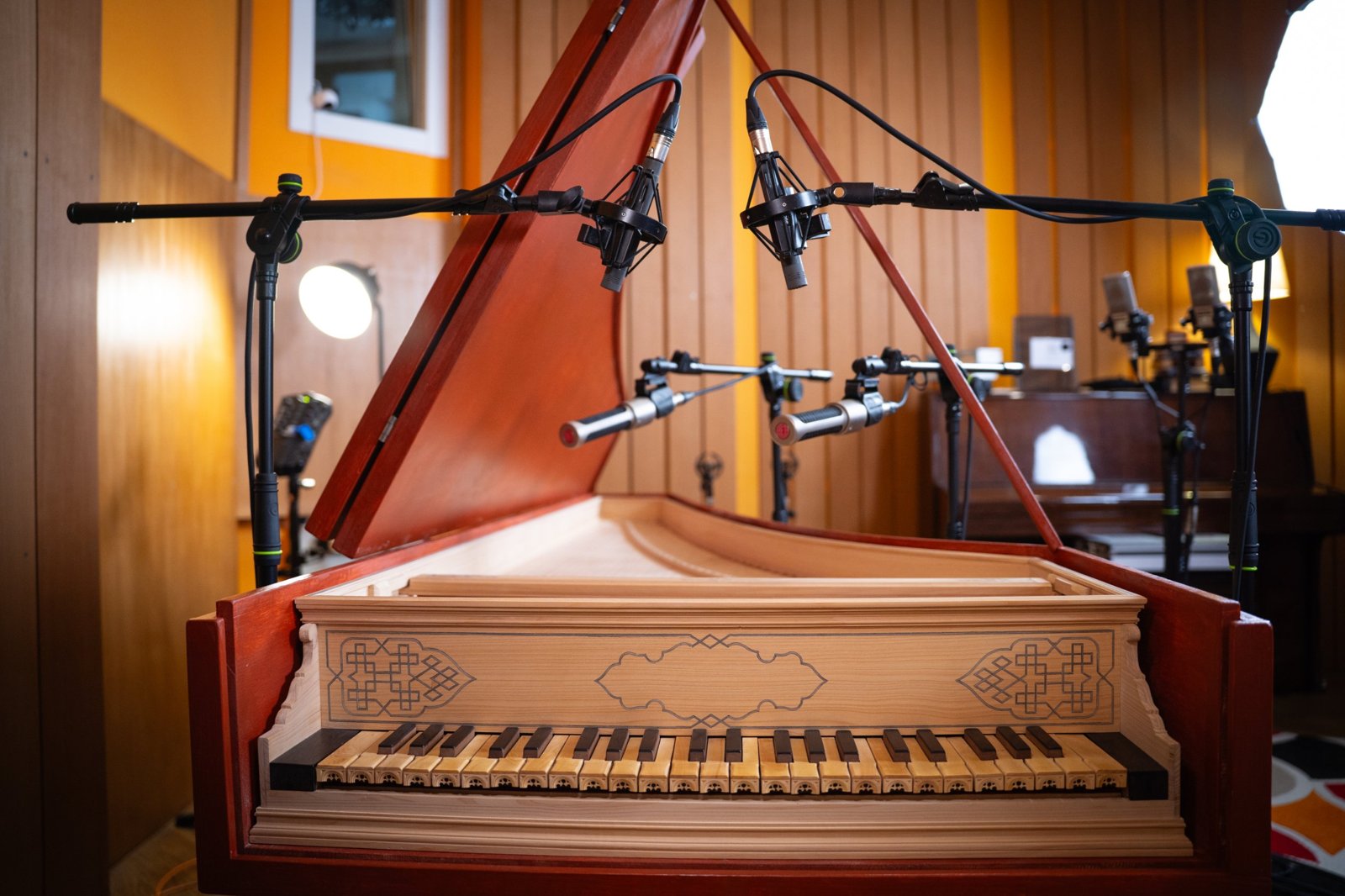}
\caption{The acoustic copy in the recording room.}
\label{fig:recording}
\end{figure}

Each of the 45 strings of the acoustic copy was recorded in isolation by Simone Coen (\cref{fig:recording}). These recordings, referred to below as \emph{targets}, serve two purposes. They supply the quantities that a bridge measurement cannot: pitch, inharmonicity, the decay time of each partial, beating, and the character of the attack (\cref{sec:calibration}). And they are the reference against which the model is ultimately judged (\cref{sec:results}).

\section{Continuous model}
\label{sec:model}

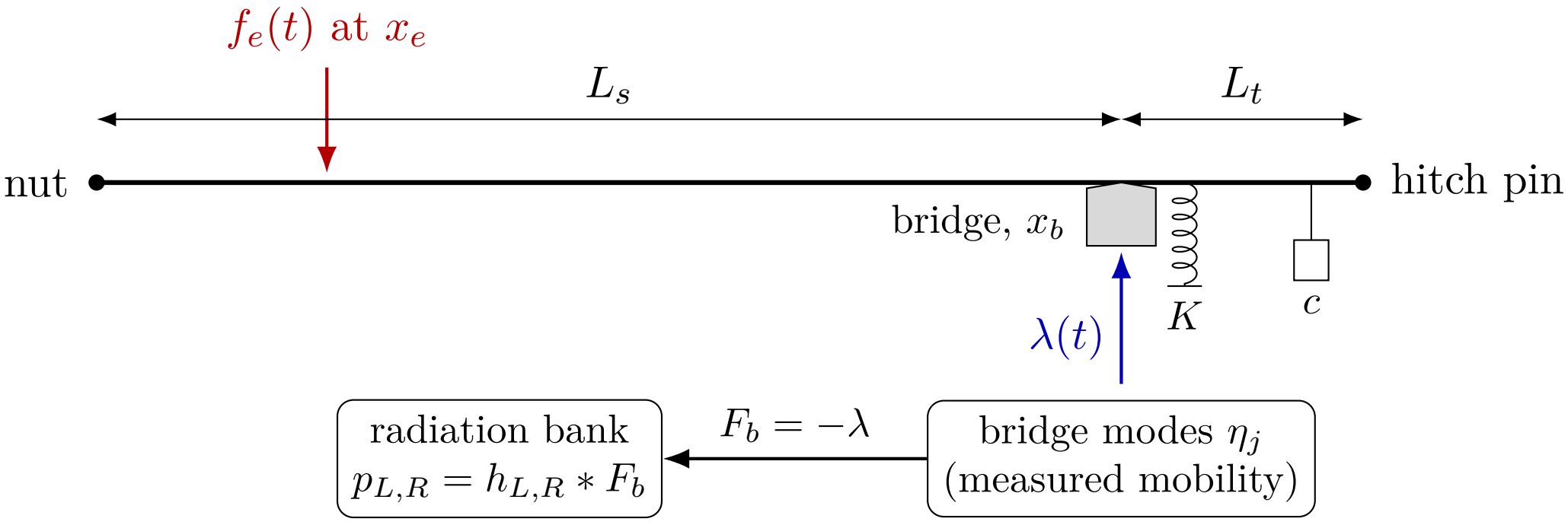
\begin{figure}[!htbp]
\centering
\begin{tikzpicture}[>=Latex, scale=1.0]
\draw[very thick] (0,0) -- (11,0);
\fill (0,0) circle (2pt) node[left=3pt] {nut};
\fill (11,0) circle (2pt) node[right=3pt] {hitch pin};
\draw[fill=black!15] (8.6,-0.05) -- (8.9,0.0) -- (9.2,-0.05) -- (9.2,-0.55) -- (8.6,-0.55) -- cycle;
\node[left] at (8.55,-0.35) {\small bridge, $x_b$};
\draw[->,thick,red!70!black] (2.0,1.0) -- (2.0,0.08) node[pos=0,above] {$f_e(t)$ at $x_e$};
\draw[decorate,decoration={coil,aspect=0.5,segment length=4pt,amplitude=3pt}] (9.45,0) -- (9.45,-0.9);
\draw (9.3,-0.9) -- (9.6,-0.9); \node[below] at (9.45,-0.9) {\small $K$};
\draw (10.55,0) -- (10.55,-0.5); \draw (10.4,-0.5) rectangle (10.7,-0.85); \node[below] at (10.55,-0.85) {\small $c$};
\draw[<->] (0,0.55) -- (8.9,0.55) node[midway,above] {$L_s$};
\draw[<->] (8.9,0.55) -- (11,0.55) node[midway,above] {$L_t$};
\draw[->,thick,blue!70!black] (8.9,-1.75) -- (8.9,-0.6) node[pos=0.35,left] {$\lambda(t)$};
\node[draw,rounded corners,align=center,font=\small] (sb) at (8.9,-2.4) {bridge modes $\eta_j$\\(measured mobility)};
\node[draw,rounded corners,align=center,font=\small] (rad) at (3.5,-2.4) {radiation bank\\$p_{L,R}=h_{L,R}*F_b$};
\draw[->,thick] (sb) -- (rad) node[midway,above,font=\small] {$F_b=-\lambda$};
\end{tikzpicture}
\caption{Model geometry, shown for the plucked string of a course; the sympathetic string meets the bridge at the same point. The string runs whole from nut to hitch pin and is plucked at $x_e$. The bridge acts as a constraint at the interior point $x_b$ and is coupled to the bridge modes fitted to the measured mobility. A point spring $K$ just beyond the bridge and a dashpot $c$ near the hitch pin act on the dead segment. The force on the bridge drives the radiation bank.}
\label{fig:geom}
\end{figure}

\subsection{String}
Consider a string of length $L$, from the nut at $x=0$ to the hitch pin at $x=L$, crossing the bridge at $x_b=\xi_bL$. The speaking length is $L_s=x_b$ and the dead segment has length $L_t=L-x_b$ (\cref{fig:geom}). Let $u(x,t)$ be its displacement normal to the soundboard. With linear mass density $\mu=\rho A$, tension $T_0$ and bending stiffness $EI$, the equation of motion is
\begin{equation}
\mu\,\pt_t^2u=T_0\,\pt_x^2u-EI\,\pt_x^4u-\mathcal L[\pt_tu]+\delta(x-x_e)f_e(t)+\delta(x-x_b)\lambda(t)-\frac{\delta\mathcal V}{\delta u}+f_t(x,t),
\label{eq:string}
\end{equation}
with simply supported ends, $u=\pt_x^2u=0$ at $x=0,L$. The terms on the right are, in order: tension, stiffness, a linear loss operator $\mathcal L$ (specified modally in \cref{sec:damping}), the plectrum force $f_e$ at the plucking point $x_e$, the force $\lambda$ exerted by the bridge, the geometric nonlinearity (\cref{sec:nl}) and the point elements on the dead segment (\cref{sec:tail}). The tension is chosen so that the speaking length sounds at the measured fundamental, $T_0=\mu(2f_0L_s)^2$. Lengths, plucking points and diameters are measured on the instrument, and the strings are brass ($\rho=\SI{8500}{kg/m^3}$).

\subsection{Bridge}
At the bridge, string and soundboard share their vertical displacement:
\begin{equation}
u(x_b,t)=u_B(t),\qquad u_B(t)=\sum_{j=1}^{J}\phi_j\,\eta_j(t).
\label{eq:constraint}
\end{equation}
Here $\eta_j$ are the modal coordinates of the mounted soundboard, seen at the string crossing through the values $\phi_j$ of the mode shapes there, and they obey
\begin{equation}
m_j\big(\ddot\eta_j+2\sigma_j\dot\eta_j+\omega_j^2\eta_j\big)=-\phi_j\,\lambda(t),\qquad j=1,\dots,J.
\label{eq:bridge}
\end{equation}
The corresponding driving-point mobility is
\begin{equation}
Y_b(s)=\sum_{j=1}^{J}\frac{\phi_j^2}{m_j}\,\frac{s}{s^2+2\sigma_js+\omega_j^2},
\label{eq:mobility}
\end{equation}
which is precisely the form in which the measurements of \cref{sec:meas} will be fitted. The coupling of strings to a bridge of finite mobility is classical~\cite{gough1981resonances,weinreich1977coupled}; here, the force $\lambda$ appears as the Lagrange multiplier associated with the holonomic constraint~\eqref{eq:constraint}. It is worth noting that the constraint does no work: the power $\lambda\,\pt_tu(x_b,t)$ that it delivers to the string is exactly the power $\lambda\,\dot u_B$ that it removes from the soundboard. Energy moves across the bridge, but is neither created nor destroyed there. The force on the bridge, which is what eventually reaches the listener, is $F_b=-\lambda$.

\paragraph{Second string.} Each course has two unison strings. In the single-register configuration considered here only one of them is plucked; the other, of identical geometry, meets the bridge at the same point and is set into vibration through it. It enters~\eqref{eq:constraint} with a weight $g_2$ (1 by default). Its modes are detuned by a constant ratio (0.5 cents by default), and its decay rates are scaled by 0.9 with a 10\% random spread per mode. It is linear.

\subsection{Dead segment}
\label{sec:tail}
Since the modal basis covers the whole string, the segment beyond the bridge is free to vibrate as a short string in its own right, with fundamental $c_0/(2L_t)$, $c_0=\sqrt{T_0/\mu}$; on the longest string this is about \SI{906}{Hz}. On the instrument, this segment is strongly damped, and a model that let it ring would be audibly wrong. Two point elements take care of this:
\begin{equation}
f_t(x,t)=-K\,u(x_s,t)\,\delta(x-x_s)-c\,\pt_tu(x_d,t)\,\delta(x-x_d).
\end{equation}
The spring $K$, at $x_s=x_b+0.05L_t$, stands for the bridge pin and the down-bearing; the dashpot $c$, at $x_d=x_b+0.9L_t$, for the losses near the hitch pin. When $c$ is close to the string impedance $Z_0=\sqrt{T_0\mu}$, the dashpot absorbs waves entering the dead segment rather than reflecting them.

\subsection{Geometric nonlinearity}
\label{sec:nl}
A string pulled sideways becomes slightly longer, and its tension rises accordingly. Neglecting longitudinal motion, the stored energy of a pretensioned string with strain $\varepsilon=\sqrt{1+(\pt_xu)^2}-1$ is $T_0\varepsilon+\tfrac{EA}{2}\varepsilon^2$. A simple identity, $\varepsilon+\tfrac12\varepsilon^2=\tfrac12(\pt_xu)^2$, splits this into a linear and a nonlinear part,
\begin{equation}
T_0\varepsilon+\frac{EA}{2}\varepsilon^2=\frac{T_0}{2}(\pt_xu)^2+\frac{G}{2}\varepsilon^2,\qquad G=EA-T_0.
\end{equation}
The first term is the tension energy already accounted for in~\eqref{eq:string}. The second defines the potential
\begin{equation}
\mathcal V[u]=\int_0^L\frac{G}{2}\Big(\sqrt{1+(\pt_xu)^2}-1\Big)^2dx,
\label{eq:V}
\end{equation}
which, for small slopes, behaves as $\int_0^L\tfrac G8(\pt_xu)^4dx$~\cite{ducceschi2022exact}. Its effects are small but audible: a slight pitch glide at the onset and a transfer of energy towards higher partials, both growing with the strength of the pluck.

\subsection{Radiation}
The pressure at each microphone is the bridge force filtered by the measured radiation response,
\begin{equation}
p_{L,R}(t)=\big(h_{L,R}*F_b\big)(t),
\label{eq:radiation}
\end{equation}
with $h_{L,R}$ represented by a modal bank (\cref{sec:radbank}). The division of labour is clean: the strings determine what is played, and the measured instrument determines how it sounds.

\section{Modal form}
\label{sec:modal}

\subsection{String modes}
With $X_m(x)=\sqrt{2/L}\,\sin(m\pi x/L)$, orthonormal on $[0,L]$, the displacement is written as $u(x,t)=\sum_{m=1}^{M}q_m(t)X_m(x)$. The eigenfrequencies of the stiff string are
\begin{equation}
\omega_m=m\,\omega_1\sqrt{1+Bm^2},\qquad \omega_1=\frac{\pi}{L}\sqrt{\frac{T_0}{\mu}},\qquad B=\frac{\pi^2EI}{T_0L^2},
\end{equation}
where $\omega_1$ is the fundamental of the \emph{whole} length $L$, not of the speaking length; in practice $B$ is identified from the target (\cref{sec:calibration}). Modes are retained up to \SI{20}{kHz}, and in any case below $0.45f_s$. On the longest string ($L_s=\SI{167.5}{cm}$, $L_t=\SI{11.5}{cm}$, $f_0=\SI{62.1}{Hz}$) this gives $M=266$.

A point that may at first seem troubling is that the sine modes of the whole length have no node at $x_b$. The node is created by the constraint, not by the basis. It is sharp only if the dead segment holds enough half-wavelengths, $(1-\xi_b)M\gg1$, which the choice of $M$ above ensures.

Projecting~\eqref{eq:string} onto $X_m$ gives
\begin{equation}
\ddot q_m+2\sigma_m\dot q_m+\omega_m^2q_m=\frac{1}{\mu}\Big[X_m(x_e)f_e+X_m(x_b)\lambda-\frac{\pt\mathcal V}{\pt q_m}-KX_m(x_s)u(x_s)-cX_m(x_d)\dot u(x_d)\Big].
\label{eq:modal}
\end{equation}

\subsection{Modal damping}
\label{sec:damping}
The decay time $T_{60,m}$ of each partial is measured on the target (\cref{sec:calibration}). This is a \emph{total} decay: it already includes the energy that the string loses into the bridge. Since the bridge is modelled explicitly, that loss would be counted twice if the measured rate were used as it stands. The bridge-induced decay rate of a string terminated on a mobility $Y_b$~\cite{woodhouse2004plucks,woodhouse2004transients},
\begin{equation}
\sigma_m^{\rm br}=\frac{T_0}{L}\,\mathrm{Re}\,Y_b(i\omega_m),
\end{equation}
is therefore subtracted:
\begin{equation}
\sigma_m=\max\!\Big(\sigma_m^{\rm meas}-\sigma_m^{\rm br},\ \tfrac12\sigma_m^{\rm meas}\Big),\qquad\sigma_m^{\rm meas}=\frac{\ln10^3}{T_{60,m}}.
\label{eq:sigma}
\end{equation}
The floor at half the measured rate is a safeguard: where the bridge fit is locally too dissipative, the string should not be left without losses of its own.

\subsection{Bridge bank}
\begin{figure}[!htbp]
\centering
\includegraphics[width=\textwidth]{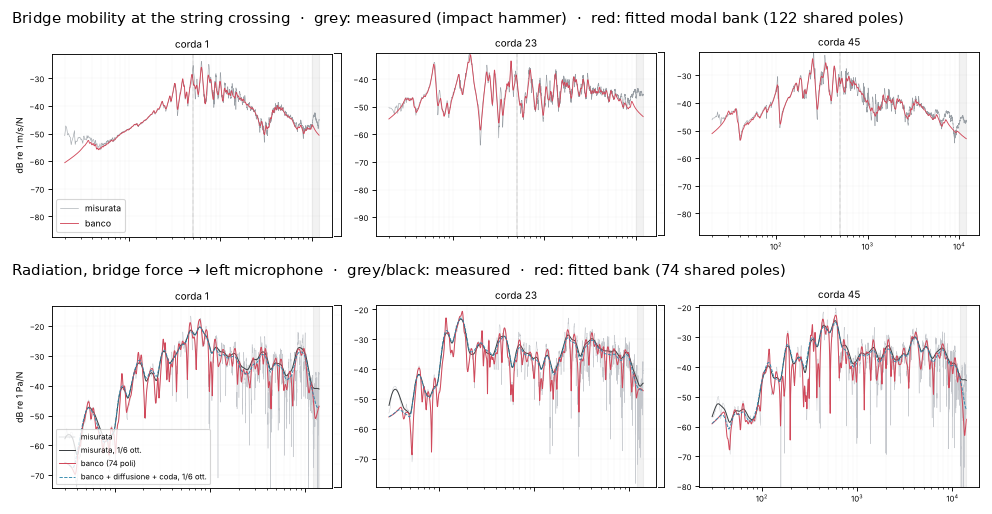}
\caption{Top: driving-point mobility at the crossings of strings 1 (C5), 23 and 45 (C1), measured (grey) and from the shared bank of $J=122$ poles (red). Bottom: radiation from the same points to the left microphone, measured (grey; black, smoothed to 1/6 octave) and from the bank of 74 poles (red). Panel titles and legends are from the analysis scripts (Italian: \emph{corda} string, \emph{misurata} measured, \emph{banco} bank).}
\label{fig:fits}
\end{figure}

The mobilities of all 45 strings are fitted jointly by a passive modal bank of $J=122$ poles. The poles are shared, since they belong to the instrument; only the residues $\beta_j^{(s)}=-\phi_j^{(s)2}/m_j\le0$ depend on the string. Below \SI{500}{Hz}, the poles are modes of the mounted board resolved by vector fitting~\cite{gustavsen1999vf} (21 of them). Above, they lie on a fixed grid of twelve per octave, in the manner of fixed-pole parallel filters~\cite{bank2008parallel}, and serve as a smooth basis rather than as identified modes. The fit band is \SI{30}{Hz}--\SI{10}{kHz} (\cref{fig:fits}). The modal masses are set to $m_j=c_b$, with $c_b=1$ unless raised in calibration step~1d, and $\phi_j=\sqrt{-\beta_jm_j}$.

\begin{figure}[!htbp]
\centering
\includegraphics[width=\textwidth]{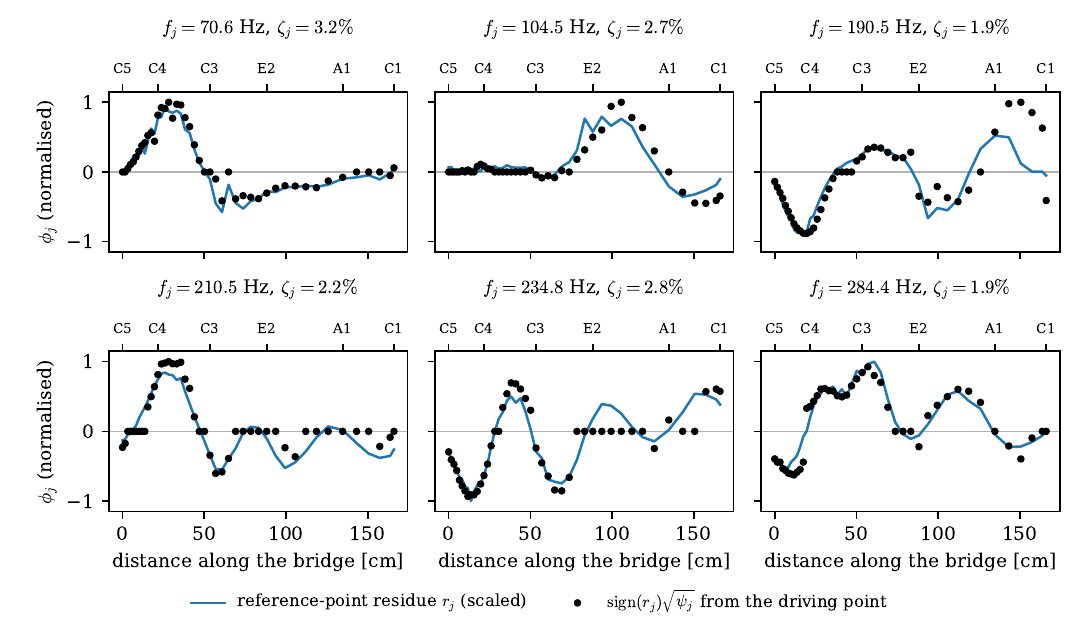}
\caption{Six resolved modes of the bridge bank, seen along the bridge from the treble end (string~1, C5) to the bass end (string~45, C1); the upper axes mark the notes of a few crossings. Dots: $\mathrm{sign}(r_j)\sqrt{\psi_j}$ from the driving-point fit. Line: residue $r_j$ of the transfer mobility to the reference accelerometer, scaled by least squares. Each mode is normalised to its maximum; frequencies and damping ratios $\zeta_j=\sigma_j/\omega_j$ are those of the shared bank.}
\label{fig:bridgemodes}
\end{figure}

\paragraph{Mode shapes along the bridge.} The driving-point fit yields $\psi_j^{(s)}=\phi_j^{(s)2}/m_j\ge0$, obtained string by string by nonnegative least squares, and thus only the magnitude of each mode shape at each crossing. The sign comes from elsewhere: the transfer mobility to the fixed reference accelerometer has residues $r_j^{(s)}=\phi_j(x_{\rm ref})\,\phi_j^{(s)}/m_j$, fitted independently with the same poles, so that $\phi_j^{(s)}\propto\mathrm{sign}(r_j^{(s)})\sqrt{\psi_j^{(s)}}$. \Cref{fig:bridgemodes} shows six of the 21 resolved modes, plotted along the bridge. The two estimates agree well (correlation 0.86--0.98 across the 45 strings), and the number of half-wavelengths along the bridge grows with frequency, as one would expect from modes of a plate seen along a line. Points at zero are strings for which the nonnegative fit has switched the mode off, simply because it is not needed to describe that string's mobility.

\paragraph{Extra modes.} Some partials, in the recordings, beat or decay in two stages. Such behaviour is familiar from the piano~\cite{weinreich1977coupled} and from other instruments with coupled strings~\cite{gough1981resonances}, and it is reproduced here in the same spirit: each such partial is given one additional bridge mode, very close to it in frequency. Coupled through the constraint, partial and extra mode form a pair of oscillators,
\begin{equation}
(s-p_n)(s-p_x)=-g^2,\qquad g^2=\frac{T_0}{L}\frac{\beta_x}{2},
\end{equation}
whose two roots give beating and a two-stage decay. The frequency offset, damping and weight of the extra mode are fitted to the envelope of the partial (\cref{sec:calibration}).

\subsection{Radiation bank}
\label{sec:radbank}
The radiation responses are treated in the same way, with a shared bank of $K_r=74$ poles per microphone and string-specific residues,
\begin{equation}
H_{L,R}^{(s)}(s)=d^{(s)}+\sum_{k=1}^{K_r}\left[\frac{\beta_k^{(s)}+i\gamma_k^{(s)}}{s-p_k}+\frac{\beta_k^{(s)}-i\gamma_k^{(s)}}{s-p_k^*}\right],\qquad p_k=-\sigma_k+i\omega_k,
\end{equation}
fitted in minimum-phase form between \SI{40}{Hz} and \SI{12}{kHz}. In discrete time, each pole pair becomes a second-order section by impulse invariance, with the weight at $h(0)$ halved. Of the measured propagation delays, only the left--right difference is kept (at most \SI{1}{ms}). A minimum-phase response concentrates its energy at the start, whereas the measured responses spread their onset over some \SI{10}{ms}; three Schroeder all-pass sections~\cite{schroeder1962reverb} (0.50, 1.15 and \SI{2.64}{ms}, gain 0.7, delays scaled by 1.13 on the right channel) restore this spread without altering the magnitude. Nor do the short poles of the fit reproduce the long reverberant part of the measured responses above a few hundred hertz. This part is added as a noise-based tail, with octave-band levels and decay times estimated once from the measurements and starting at \SI{20}{ms}.

\subsection{Assembled system}
Let the coordinates of the plucked string, the second string and the bridge be collected in $\bm y=(\bm q_1,\bm q_2,\bm\eta)\in\mathbb R^{N}$, $N=2M+J$, with diagonal mass matrix $\bm{\mathsf M}=\mathrm{diag}(\mu\bm I_M,\mu\bm I_M,\bm m)$, frequency matrix $\bm\Omega$ and loss matrix $\bm\Sigma$. With the constraint vector
\begin{equation}
\bm g=\begin{pmatrix}\bm X(x_b)\\ g_2\bm X(x_b)\\ -\bm\phi\end{pmatrix},\qquad \bm X(x)=\big(X_1(x),\dots,X_M(x)\big)\T,
\end{equation}
the constraint~\eqref{eq:constraint}, written for both strings, reads simply $\bm g\T\bm y=0$, and the system becomes
\begin{equation}
\ddot{\bm y}+2\bm\Sigma\dot{\bm y}+\bm\Omega^2\bm y=\bm{\mathsf M}^{-1}\Big(\bm b_ef_e+\bm g\lambda-\nabla_{\bm y}\mathcal V-\bm U\bm D\bm U\T\bm y-\bm U\bm C\bm U\T\dot{\bm y}\Big),\qquad\bm g\T\bm y=0.
\label{eq:system}
\end{equation}
Here $\bm b_e=(\bm X(x_e),\bm0,\bm0)$; $\bm U$ ($N\times4$) holds the mode shapes at $x_s$ and $x_d$ on both strings, with $\bm D=\mathrm{diag}(K,K,0,0)$ and $\bm C=\mathrm{diag}(0,0,c,c)$. Note that the same vector $\bm g$ both distributes the multiplier and defines the constraint. This collocation is what makes the coupling lossless, and it will be seen to carry over to the discrete setting.

\section{Time-stepping scheme}
\label{sec:scheme}

\subsection{Notation}
With time step $k=1/f_s$, $f_s=\SI{48}{kHz}$, and $y^n\approx y(nk)$, the following difference and averaging operators are used:
\begin{gather}
\dtp y^n=\frac{y^{n+1}-y^n}{k},\quad\dtd y^n=\frac{y^{n+1}-y^{n-1}}{2k},\quad\dtt y^n=\frac{y^{n+1}-2y^n+y^{n-1}}{k^2},\\ \mtp y^n=\frac{y^{n+1}+y^n}{2},\quad\mtd y^n=\frac{y^{n+1}+y^{n-1}}{2}.
\end{gather}

\subsection{Single oscillator with exact parameters}
Each modal coordinate is advanced by
\begin{equation}
\dtt y^n+2\tilde\sigma\,\dtd y^n+\tilde\omega^2\,\frac{y^{n+1}+2y^n+y^{n-1}}{4}=r^n,
\label{eq:osc}
\end{equation}
a centred scheme in which the stiffness term is averaged with weights $\tfrac14,\tfrac12,\tfrac14$~\cite{bilbao2009nss}. The tilde parameters are not the physical ones. For $r^n=0$, the characteristic roots of~\eqref{eq:osc} are $z_\pm=e^{(-\sigma\pm i\omega_d)k}$, with $\omega_d=\sqrt{\omega^2-\sigma^2}$, if and only if
\begin{equation}
\tilde\omega^2=\frac{4}{k^2}\,\frac{1-2e^{-\sigma k}\cos\omega_dk+e^{-2\sigma k}}{1+2e^{-\sigma k}\cos\omega_dk+e^{-2\sigma k}},\qquad
\tilde\sigma=\frac{2}{k}\,\frac{1-e^{-2\sigma k}}{1+2e^{-\sigma k}\cos\omega_dk+e^{-2\sigma k}}.
\label{eq:exact}
\end{equation}
These follow directly by matching the sum and product of the roots of $(1+a+b)z^2-2(1-a)z+(1+a-b)=0$, $a=k^2\tilde\omega^2/4$, $b=k\tilde\sigma$, to $2e^{-\sigma k}\cos\omega_dk$ and $e^{-2\sigma k}$. Every free mode then rings at exactly the prescribed frequency and decays at exactly the prescribed rate, at any frequency below Nyquist. This may seem a fussy point; it is not. A few cents of numerical mistuning in the upper partials is enough to make a note sound synthetic. It is equally important to correct $\sigma$ as well as $\omega$: near Nyquist the denominator in~\eqref{eq:exact} becomes small, and an uncorrected decay rate would leave the highest modes badly underdamped.\footnote{The released implementation uses $\tilde\sigma=\tfrac4k(1-e^{-\sigma k})/(1+2e^{-\sigma k}\cos\omega_dk+e^{-2\sigma k})$, which differs from~\eqref{eq:exact} by a relative factor $1+O(\sigma k)$, that is, by less than 1\% for decay rates below \SI{e3}{s^{-1}}.}

\paragraph{Energy.} Multiplying~\eqref{eq:osc} by $\dtd y^n$, and using the identities $\dtt y^n\,\dtd y^n=\dtm\big(\tfrac12(\dtp y^n)^2\big)$ and $\tfrac14(y^{n+1}+2y^n+y^{n-1})\dtd y^n=\dtm\big(\tfrac12(\mtp y^n)^2\big)$, one obtains
\begin{equation}
\dtm\mathfrak h^{n+\frac12}=-2\tilde\sigma(\dtd y^n)^2+r^n\dtd y^n,\qquad\mathfrak h^{n+\frac12}=\tfrac12(\dtp y^n)^2+\tfrac12\tilde\omega^2(\mtp y^n)^2\ \ge0.
\label{eq:oscenergy}
\end{equation}
The scheme is thus unconditionally stable whenever $\tilde\omega^2,\tilde\sigma\ge0$, which~\eqref{eq:exact} guarantees.

\subsection{Coupled linear update}
Applying~\eqref{eq:osc} to every coordinate of~\eqref{eq:system}, with the multiplier and the external forces taken at time step $n$, and discretising the dead-segment terms in a manner consistent with~\eqref{eq:osc} (the spring with weights $\tfrac14,\tfrac12,\tfrac14$, the dashpot with $\dtd$), leads to
\begin{equation}
\bm A\,\bm y^{n+1}=\bm r^n+k^2\bm{\mathsf M}^{-1}\big(\bm b_e\bar f_e^{\,n}+\bm g\lambda^n\big),\qquad
\bm A=\bm\Lambda+\bm{\mathsf M}^{-1}\bm U\bm W\bm U\T,
\label{eq:update}
\end{equation}
where $\bm\Lambda=\mathrm{diag}\big(1+k\tilde{\bm\sigma}+\tfrac{k^2}4\tilde{\bm\omega}^2\big)$, $\bm W=\mathrm{diag}\big(\tfrac{k^2}{4}K,\tfrac{k^2}{4}K,\tfrac k2c,\tfrac k2c\big)$, $\bm r^n$ collects known terms from steps $n$ and $n-1$, and $\bar f_e^{\,n}=\tfrac12(f_e^n+f_e^{n-1})$. The multiplier $\lambda^n$ is determined by requiring that the constraint hold at the new time step,
\begin{equation}
\bm g\T\bm y^{n+1}=0.
\label{eq:dconstraint}
\end{equation}

\paragraph{Solution.} The matrix $\bm A$ is diagonal, apart from a constant term of rank at most four. Its inverse is applied through the Woodbury identity,
\begin{equation}
\bm A^{-1}\bm v=\bm\Lambda^{-1}\bm v-\bm Z\bm S\,\bm U\T\bm\Lambda^{-1}\bm v,\qquad\bm Z=\bm\Lambda^{-1}\bm{\mathsf M}^{-1}\bm U,\quad\bm S=\big(\bm W^{-1}+\bm U\T\bm Z\big)^{-1},
\end{equation}
where the $4\times4$ matrix $\bm S$ is computed once (columns with zero weight are dropped). Writing $\bm y^{n+1}=\bm A^{-1}\bm r'^{\,n}+k^2\lambda^n\bm A^{-1}\bm{\mathsf M}^{-1}\bm g$ and substituting into~\eqref{eq:dconstraint} gives the multiplier explicitly:
\begin{equation}
\lambda^n=-\frac{\bm g\T\bm A^{-1}\bm r'^{\,n}}{k^2\,\bm g\T\bm A^{-1}\bm{\mathsf M}^{-1}\bm g}.
\label{eq:lambda}
\end{equation}
The vector $\bm A^{-1}\bm{\mathsf M}^{-1}\bm g$ and the scalar denominator do not change in time and are precomputed; what remains is a Sherman--Morrison update of rank one. The denominator is positive, since $\bm A^{-1}\bm{\mathsf M}^{-1}=(\bm{\mathsf M}\bm A)^{-1}$ and $\bm{\mathsf M}\bm A=\bm{\mathsf M}\bm\Lambda+\bm U\bm W\bm U\T$ is symmetric positive definite. The output of the string model is $F_b^n=-\lambda^n$.

\paragraph{Discrete energy balance.} Consider the total discrete energy
\begin{equation}
\mathfrak H^{n+\frac12}=\sum_i\mathsf M_{ii}\,\mathfrak h_i^{n+\frac12}+\frac K2\sum_{\rm strings}\big(\mtp u^n(x_s)\big)^2,
\label{eq:Htot}
\end{equation}
with $\mathfrak h_i$ as in~\eqref{eq:oscenergy}. Taking the inner product of the update with $\bm{\mathsf M}\,\dtd\bm y^n$, and applying~\eqref{eq:oscenergy} coordinate by coordinate, one obtains, for $\mathcal V=0$,
\begin{equation}
\dtm\mathfrak H^{n+\frac12}=-2\sum_i\mathsf M_{ii}\tilde\sigma_i(\dtd y_i^n)^2-c\sum_{\rm strings}\big(\dtd u^n(x_d)\big)^2+\bar f_e^{\,n}\,\dtd u^n(x_e).
\label{eq:Hbalance}
\end{equation}
The multiplier contributes $\lambda^n\,\bm g\T\dtd\bm y^n=\lambda^n(\bm g\T\bm y^{n+1}-\bm g\T\bm y^{n-1})/2k$, which vanishes because~\eqref{eq:dconstraint} holds at every step. The spring term, with weights $\tfrac14,\tfrac12,\tfrac14$, telescopes exactly as the modal stiffness does, and the dashpot term is a nonnegative dissipation.
The discrete energy is nonnegative and, in the absence of forcing, nonincreasing; the scheme is therefore stable for any time step. The constraint, in particular, behaves in discrete time exactly as it does in continuous time: it moves energy between string and soundboard without creating any.

\subsection{Nonlinearity: scalar auxiliary variable}
Nonlinear terms are, as a rule, where numerical schemes for sound synthesis lose their good behaviour. Energy-conserving schemes for nonlinear strings are available~\cite{chabassier2010energy}, but they are generally implicit. The approach followed here is the scalar auxiliary variable (SAV) method~\cite{shen2018sav,ducceschi2022exact,ducceschi2021collisions}, which renders the update linear while preserving an energy balance. The potential is evaluated on the slope sampled at $N_g\ge M$ midpoints $x_g=(g-\tfrac12)h$, $h=L/N_g$: $\bm w=\bm R\bm q$, with $R_{gm}=\sqrt{2/L}\,(m\pi/L)\cos(m\pi x_g/L)$, and $\mathcal V\approx\mathcal V_h(\bm w)=h\sum_g\tfrac G2\big(\sqrt{1+w_g^2}-1\big)^2$. Only modes below \SI{5}{kHz} take part (83 of 266 on the longest string). Introduce $\psi=\sqrt{2\mathcal V_h+\epsilon}$ and
\begin{equation}
\bm e(\bm w)=\frac{\nabla_{\bm w}\mathcal V_h}{\sqrt{2\mathcal V_h+\epsilon}},\qquad\nabla_{\bm q}\mathcal V=\bm R\T\bm e\,\psi,\qquad\dot\psi=\bm e\T\dot{\bm w}.
\end{equation}
The discretisation is
\begin{equation}
\psi^{n+1}=\psi^{n-1}+\bm e^{n\,\mathsf T}\big(\bm w^{n+1}-\bm w^{n-1}\big),\qquad\nabla_{\bm q}\mathcal V\big|^n\approx\bm R\T\bm e^n\,\mtd\psi^n,
\end{equation}
with $\bm e^n=\bm e(\bm w^n)$ evaluated explicitly. The nonlinear force is now linear in $\bm y^{n+1}$, and the work it does over one step is
\begin{equation}
-\mtd\psi^n\,\bm e^{n\,\mathsf T}\dtd\bm w^n=-\frac{(\psi^{n+1}+\psi^{n-1})(\psi^{n+1}-\psi^{n-1})}{4k}=-\dtd\Big(\tfrac12\psi^2\Big)^n,
\end{equation}
so that $\mathfrak H^{n+\frac12}+\tfrac14\big((\psi^{n+1})^2+(\psi^n)^2\big)$ satisfies the balance~\eqref{eq:Hbalance}. A drift-control term keeps $\psi$ close to $\sqrt{2\mathcal V_h(\bm w^n)}$, by replacing $\bm e^n$ with $\bm e^n-\lambda_s(\psi^{n-1}-\sqrt{2\mathcal V_h})\,\dtd\bm w/\|\dtd\bm w\|$, $\lambda_s=1$; it alters the auxiliary dynamics but not the structure of the update.

In matrix terms, the SAV adds to $\bm A$ a rank-one matrix, $k^2\bm{\mathsf M}^{-1}\bm R\T\bm e^n\,\tfrac12\bm e^{n\,\mathsf T}\bm R$, which now changes from one step to the next. It is handled by a second Sherman--Morrison correction, applied on top of the constrained solve. The multiplier is computed after both corrections, so that the constraint continues to hold in the nonlinear regime.

\subsection{Cost}
Each time step requires two applications of $\bm A^{-1}$ (a diagonal solve and a rank-four Woodbury correction each), a handful of inner products of length $N=2M+J$, and the products $\bm R\bm q$ and $\bm R\T\bm e$, of size $N_g\times M_{\rm nl}$. No matrix is formed or factorised inside the loop. The linear part costs $O(N)$ operations per step; the nonlinear slope evaluation dominates. It is perhaps worth remarking that this efficiency was not obtained by optimising code. It follows from the structure of the model: in isolation, string and soundboard are long lists of independent oscillators, and the few things that couple them are each of very low rank.

\section{Excitation}
\label{sec:excitation}

\begin{figure}[!htbp]
\centering
\includegraphics[width=0.85\textwidth]{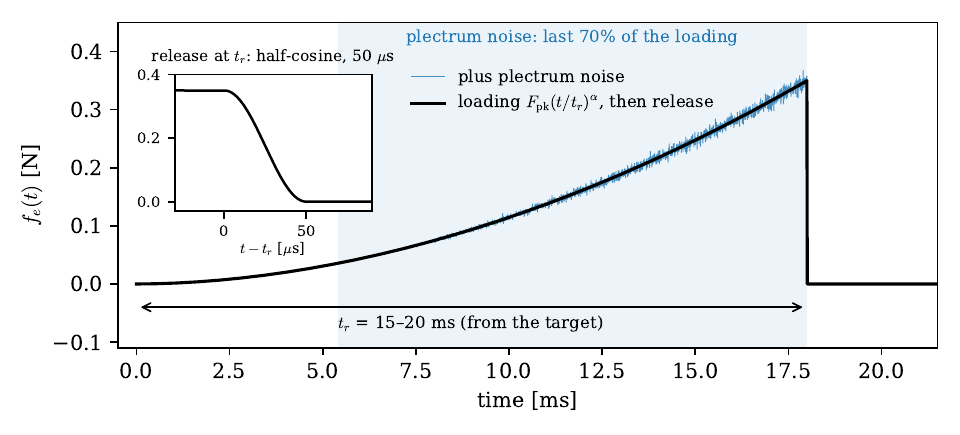}\\[2pt]
{\small (a)}\\[6pt]
\begin{tikzpicture}[>=Latex,font=\small,
  box/.style={draw,rounded corners=2pt,align=center,minimum height=8mm,inner sep=4pt},
  sum/.style={draw,circle,inner sep=1pt}]
\node[box,fill=red!6] (load) {loading $+$ release\\$F_{\rm pk}(t/t_r)^\alpha$};
\node[sum,right=6mm of load] (s1) {$+$};
\node[box,fill=red!6,above=4mm of s1] (hiss) {plectrum noise};
\node[box,fill=blue!6,right=6mm of s1] (str) {strings $+$ bridge\\(constrained modal system)};
\node[sum,right=6mm of str] (s2) {$+$};
\node[box,fill=orange!10,above=4mm of s2] (click) {bridge click\\(from target)};
\node[box,fill=blue!6,right=6mm of s2] (rad) {radiation\\$h_{L,R}$};
\draw[->] (load) -- (s1); \draw[->] (hiss) -- (s1);
\draw[->] (s1) -- node[below]{$f_e$} (str);
\draw[->] (str) -- node[below]{$F_b$} (s2); \draw[->] (click) -- (s2);
\draw[->] (s2) -- (rad);
\end{tikzpicture}\\[2pt]
{\small (b)}
\caption{The pluck. (a)~Plectrum force on the string for $t_r=\SI{18}{ms}$, $\alpha=1.9$, $F_{\rm pk}=\SI{0.35}{N}$: convex loading, release by a half-cosine in \SI{50}{\micro s} (inset), and band-limited plectrum noise over the last 70\% of the loading (noise level exaggerated for visibility). (b)~Where the three components enter: loading and plectrum noise drive the string at the plucking point; the click is added to the bridge force, before radiation.}
\label{fig:pluck}
\end{figure}

A quill does not strike a string. It catches it, bends it a little further for some tens of milliseconds, and then slips off. The plectrum force is modelled accordingly, in three components (\cref{fig:pluck}).
\begin{enumerate}
\item \emph{Loading and release.} $f_e(t)=F_{\rm pk}(t/t_r)^{\alpha}$ for $0\le t<t_r$, followed by a release to zero along a half-cosine of \SI{50}{\micro s}, with $\alpha=1.9$ and $F_{\rm pk}=\SI{0.35}{N}$. The loading time $t_r$, between 15 and \SI{20}{ms}, is measured on the target (step~1e). Since the output is level-matched, $F_{\rm pk}$ serves only to set how strongly the nonlinearity acts.
\item \emph{Plectrum noise.} White noise, band-limited to 30\,Hz--18\,kHz, with a rising envelope over the last 70\% of the loading, added to $f_e$.
\item \emph{Bridge click.} The first 1--1.5 periods (at most \SI{12}{ms}) of the target recording at the onset, high-passed at \SI{100}{Hz}, emphasised between 8 and \SI{15}{kHz} and given a \SI{4}{ms} exponential decay, added directly to $F_b$.
\end{enumerate}
The second and third components are phenomenological, and their levels are learnt from the target (step~1e). The click, in particular, is borrowed from the recording rather than modelled, and it is fair to say so.

\section{Calibration against the recordings}
\label{sec:calibration}
Each string is calibrated once, and the results are stored. Steps 1c--1e render short notes with the complete model and compare them with the target; they are, in effect, small listening tests carried out by the computer.
\begin{description}[style=unboxed,leftmargin=0pt]
\item[0a. Pitch and inharmonicity.] $f_0$ and $B$ are obtained by tracking the partials of the target, $f_n=nf_0\sqrt{1+Bn^2}$.
\item[0b. Partial decay.] $T_{60,m}$ is obtained by exponential fits to the partial envelopes of the target.
\item[1c. Dead segment.] Four-second notes are rendered with $K\in\{0,10^4,3{\cdot}10^4,10^5,3{\cdot}10^5,10^6\}\,$N/m and then, with the best $K$ and with $K=0$, with dashpots $c=aZ_0$, $a\in\{0.25,0.5,1\}$. The score combines the error in $T_{60}$ over up to 80 partials (up to \SI{8}{kHz}), the presence of partials that ring too long, and spectral peaks outside the harmonic series.
\item[1d. Decay correction.] A six-second note is rendered. For each partial with a clean decay ($R^2>0.85$), the ratio of synthetic to target $T_{60}$ rescales the input $T_{60,m}$ (clamped to 0.4--2.5); above the last such partial, the median ratio of the upper ones is applied. If the bridge accounts for more than 70\% of the target loss on partials 1--3, the bridge is stiffened ($c_b$ increased) and the step repeated.
\item[1a. Pitch trim.] Coupling to the bridge shifts the sounding pitch slightly (by $+2.2$ cents on the longest string). The mean deviation in cents of partials 2--12 from the target is removed by a global trim.
\item[1b. Extra modes.] For each partial that beats or decays in two stages, the parameters of the extra mode are fitted to the envelope in dB by multi-start least squares. An extra mode is retained if it lowers the envelope error by a minimum amount, or by at least \SI{0.4}{dB} and to at most 70\% of the error without it.
\item[1e. Attack.] Two short notes (without and with plectrum noise), the click at unit level and the key noise are passed through the same linear chain. Their energies in time--frequency cells around the onset (1--3, 3--8 and 8--16\,kHz, windows up to \SI{160}{ms}, energy measured between partials; and 30\,Hz--$0.8f_0$ for the key thump) are combined as $E_i=E_{0,i}+hE_{H,i}+cE_{C,i}+k_{\rm lo}E_{K{\rm lo},i}+k_{\rm hi}E_{K{\rm hi},i}$, and the nonnegative gains are found by minimising a Cauchy loss on the error in dB (scale \SI{6}{dB}). The robust loss ensures that a cell which no component can explain does not drag the others to their bounds.
\end{description}
The learnt values act as defaults. A player or sound designer may scale them afterwards, which is a reminder that calibration fixes a starting point, not a final answer.

\section{Output stage}
\label{sec:output}
The radiated signal passes through five further stages: (i) a 1/6-octave spectral equaliser, computed from the average spectra (first \SI{4}{s}) of target and synthesis, clipped to $[-10,+18]$\,dB, restricted to cuts below $0.8f_0$, faded out between 14 and \SI{18}{kHz}, and implemented as a minimum-phase FIR filter; (ii) summation to mono below \SI{600}{Hz}, since the target is essentially mono in that range; (iii) a single level match over the first second; (iv) the dead-key noise described below; (v) a noise floor with the spectrum of the recording's own floor, measured between partials (20th percentile, capped at \SI{-32}{dB} relative to the note).

\paragraph{Dead-key noise.} Pressing a harpsichord key produces sounds that have nothing to do with the strings: the key meeting its rail, the jack rising and falling in its guides, the damper settling on the string. Players know these sounds well, and an instrument without them sounds curiously disembodied. They lie outside the string model, and were recorded on the acoustic copy as five takes of a \emph{dead key}, that is, a key played with its strings damped, so that only the mechanism is heard. For each string, one of the five takes is chosen in rotation and placed before the note onset, with the same lead as in the target. Its level is set by two gains, below and above \SI{300}{Hz} (roughly, the thump of the key and the click of the jack), learnt from the target in step~1e and then scaled by 0.6.

\section{Results}
\label{sec:results}

\paragraph{Fits.} \Cref{fig:fits} compares the bridge and radiation banks with the measurements for three strings. With 122 shared poles, the mobility fit follows the measured responses to within a few dB over most of the band. Deviations appear above a few kHz on the bass strings, where, as noted in \cref{sec:meas}, the measured conductance itself is unreliable. The 74-pole radiation bank follows the smoothed responses, and the all-pass sections and the noise tail restore their temporal spread.

\begin{figure}[!htbp]
\centering
\includegraphics[width=\textwidth]{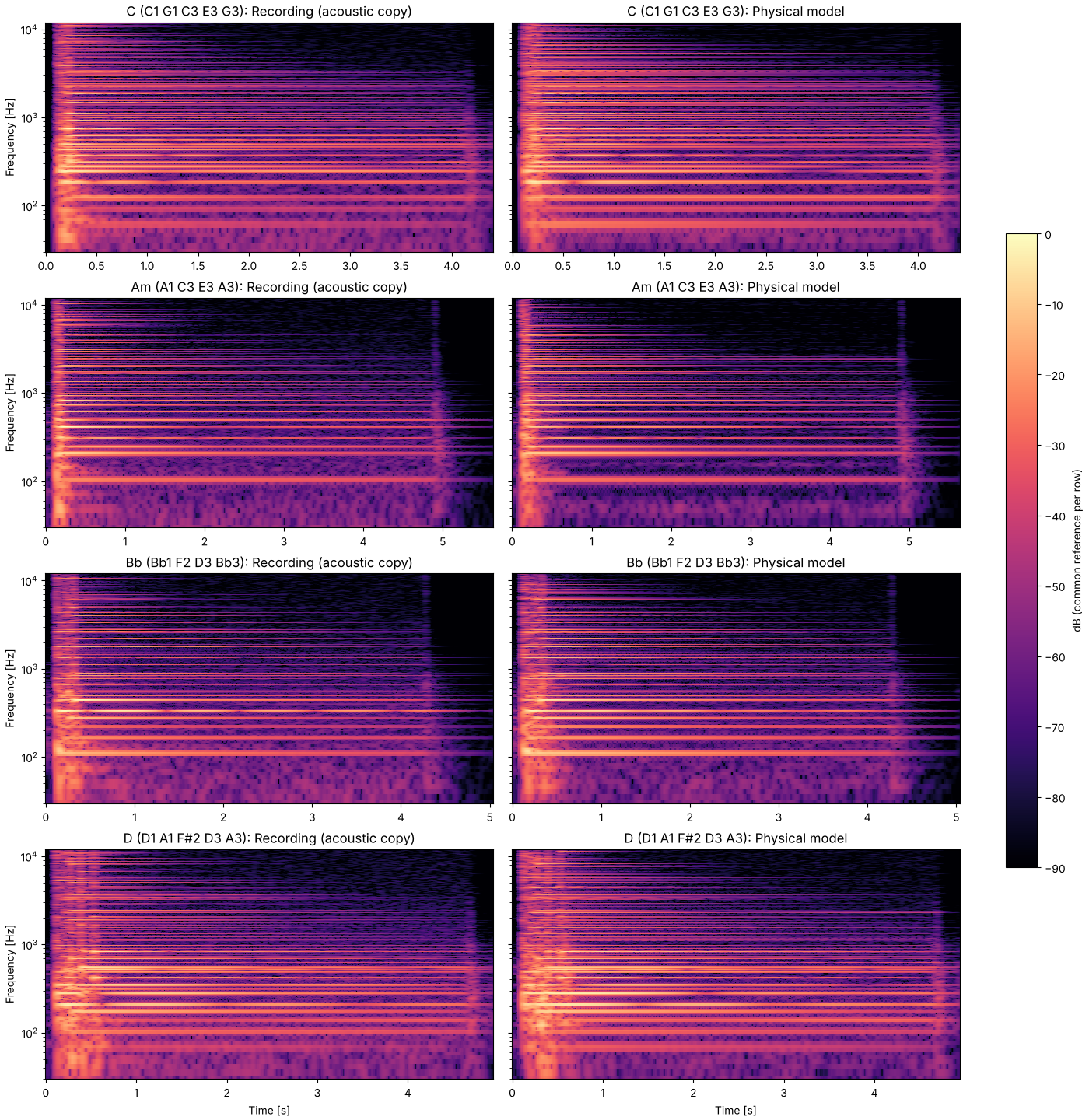}
\caption{Spectrograms of four chords from the same performance. Left: recorded notes of the acoustic copy. Right: physical model. Common dB reference for each row.}
\label{fig:chords}
\end{figure}

\paragraph{Chords.} The most direct test is to listen, and to look. A sequence of thirteen chords on the lower half of the keyboard, each held for about \SI{4.5}{s}, was rendered twice with an identical performance (same onsets, roll, dynamics and damping): once from the target recordings and once from the model, each note matched in K-weighted loudness to its counterpart. \Cref{fig:chords} shows four of the chords. Above about \SI{100}{Hz} the two spectrograms coincide nearly line by line, in partial frequencies, beating patterns and decays. Below \SI{100}{Hz}, the fundamentals of the lowest strings are stronger and longer in the model (most visibly the line of C1, near \SI{62}{Hz}), and the recordings carry a broadband noise floor that the model, reasonably enough, does not.

\section{Conclusions}
A harpsichord course has been modelled as two whole strings, from nut to hitch pin, meeting a measured bridge at a single interior point. This one choice accounts for the dead segment, the exchange of energy between strings and soundboard, the sympathetic string and the extra modes responsible for beating, all within a single constrained system. Exact modal parameters, a lossless collocated constraint, low-rank corrections for the point elements and a SAV treatment of the nonlinearity lead to a scheme that is unconditionally stable and costs $O(N)$ operations per step in its linear part. Driven by measured bridge mobilities and radiation responses, and calibrated on recordings of the acoustic copy, the model reproduces the time--frequency structure of the recorded instrument above \SI{100}{Hz} closely.

A copy of this kind is not a substitute for the instrument, nor for its acoustic copy. It is perhaps best thought of as a third way of keeping an instrument alive: one in which what is preserved is not the object, nor a recording of it, but an account of how it works, precise enough to be played.

\section*{Acknowledgements}
This work was supported by the European Research Council (ERC) under the European Union's Horizon 2020 research and innovation programme (Starting Grant NEMUS, grant agreement No.~950084) (\url{https://nemusproject.eu}). The author thanks Roberto Livi for building the acoustic copy and Simone Coen for its recordings.


\begin{thebibliography}{99}
\bibitem{bank2008parallel} B.~Bank, Perceptually motivated audio equalization using fixed-pole parallel second-order filters, \emph{IEEE Signal Process. Lett.} 15, 477--480, 2008.
\bibitem{bensa2003piano} J.~Bensa, S.~Bilbao, R.~Kronland-Martinet, J.~O.~Smith, The simulation of piano string vibration: from physical models to finite difference schemes and digital waveguides, \emph{J. Acoust. Soc. Am.} 114(2), 1095--1107, 2003.
\bibitem{bilbao2009nss} S.~Bilbao, \emph{Numerical Sound Synthesis: Finite Difference Schemes and Simulation in Musical Acoustics}, Wiley, 2009.
\bibitem{chabassier2010energy} J.~Chabassier, P.~Joly, Energy preserving schemes for nonlinear Hamiltonian systems of wave equations: application to the vibrating piano string, \emph{Comput. Methods Appl. Mech. Eng.} 199(45--48), 2779--2795, 2010.
\bibitem{chabassier2013piano} J.~Chabassier, A.~Chaigne, P.~Joly, Time domain simulation of a piano. Part 1: model description, \emph{ESAIM: Math. Model. Numer. Anal.} 48(5), 1241--1278, 2014.
\bibitem{chaigne2016acoustics} A.~Chaigne, J.~Kergomard, \emph{Acoustics of Musical Instruments}, Springer, 2016.
\bibitem{ducceschi2021collisions} M.~Ducceschi, S.~Bilbao, S.~Willemsen, S.~Serafin, Linearly-implicit schemes for collisions in musical acoustics based on energy quadratisation, \emph{J. Acoust. Soc. Am.} 149(5), 3502--3516, 2021.
\bibitem{ducceschi2022exact} M.~Ducceschi, S.~Bilbao, Simulation of the geometrically exact nonlinear string via energy quadratisation, \emph{J. Sound Vib.} 534, 117021, 2022.
\bibitem{ewins2000modal} D.~J.~Ewins, \emph{Modal Testing: Theory, Practice and Application}, 2nd ed., Research Studies Press, Baldock, 2000.
\bibitem{fletcher1977harpsichord} N.~H.~Fletcher, Analysis of the design and performance of harpsichords, \emph{Acustica} 37, 139--147, 1977.
\bibitem{fletcher1998physics} N.~H.~Fletcher, T.~D.~Rossing, \emph{The Physics of Musical Instruments}, 2nd ed., Springer, 1998.
\bibitem{gough1981resonances} C.~E.~Gough, The theory of string resonances on musical instruments, \emph{Acustica} 49, 124--141, 1981.
\bibitem{gustavsen1999vf} B.~Gustavsen, A.~Semlyen, Rational approximation of frequency domain responses by vector fitting, \emph{IEEE Trans. Power Deliv.} 14(3), 1052--1061, 1999.
\bibitem{karjalainen1998plucked} M.~Karjalainen, V.~V\"alim\"aki, T.~Tolonen, Plucked-string models: from the Karplus--Strong algorithm to digital waveguides and beyond, \emph{Comput. Music J.} 22(3), 17--32, 1998.
\bibitem{nemus2026trasuntino} NEMUS project, \emph{The 1547 Trasuntino Harpsichord: Digitising the Unplayable}, case study, 11 June 2026. \url{https://nemusproject.eu/case-studies/trasuntino-restoration/}
\bibitem{schroeder1962reverb} M.~R.~Schroeder, Natural sounding artificial reverberation, \emph{J. Audio Eng. Soc.} 10(3), 219--223, 1962.
\bibitem{shen2018sav} J.~Shen, J.~Xu, J.~Yang, The scalar auxiliary variable (SAV) approach for gradient flows, \emph{J. Comput. Phys.} 353, 407--416, 2018.
\bibitem{smith1992waveguide} J.~O.~Smith, Physical modeling using digital waveguides, \emph{Comput. Music J.} 16(4), 74--91, 1992.
\bibitem{valimaki2004harpsichord} V.~V\"alim\"aki, H.~Penttinen, J.~Knif, M.~Laurson, C.~Erkut, Sound synthesis of the harpsichord using a computationally efficient physical model, \emph{EURASIP J. Appl. Signal Process.} 2004(7), 934--948, 2004.
\bibitem{valimaki2006rpp} V.~V\"alim\"aki, J.~Pakarinen, C.~Erkut, M.~Karjalainen, Discrete-time modelling of musical instruments, \emph{Rep. Prog. Phys.} 69(1), 1--78, 2006.
\bibitem{vanwalstijn2016tanpura} M.~van~Walstijn, J.~Bridges, S.~Mehes, A real-time synthesis oriented tanpura model, \emph{Proc. 19th Int. Conf. Digital Audio Effects (DAFx-16)}, Brno, 175--182, 2016.
\bibitem{weinreich1977coupled} G.~Weinreich, Coupled piano strings, \emph{J. Acoust. Soc. Am.} 62(6), 1474--1484, 1977.
\bibitem{woodhouse2004plucks} J.~Woodhouse, On the synthesis of guitar plucks, \emph{Acta Acust. united Ac.} 90(5), 928--944, 2004.
\bibitem{woodhouse2004transients} J.~Woodhouse, Plucked guitar transients: comparison of measurements and synthesis, \emph{Acta Acust. united Ac.} 90(5), 945--965, 2004.
\end{thebibliography}
\end{document}